\documentclass[reqno,11pt]{amsart}
\usepackage[utf8]{inputenc}
\usepackage[english]{babel}
\usepackage[shortlabels]{enumitem}
\usepackage{xcolor}
\usepackage[colorlinks=true,linkcolor=blue,citecolor=green!50!black,urlcolor=purple]{hyperref}
\usepackage[left=2.5cm,right=2.5cm,bottom=2cm]{geometry}
\usepackage{amsmath,amssymb,amsthm}
\usepackage{mathrsfs}
\usepackage[nameinlink,noabbrev]{cleveref}

\newcommand{\D}{\mathbb{D}}
\newcommand{\R}{\mathbb{R}}
\newcommand{\N}{\mathbb{N}}
\newcommand{\T}{\mathbb{T}}

\renewcommand{\P}{\mathbb{P}}

\newcommand{\eps}{\varepsilon}
\newcommand{\supp}{\operatorname{supp}}

\DeclareMathOperator{\Span}{span}
\DeclareMathOperator{\Div}{div}
\DeclareMathOperator{\curl}{curl}

\newtheorem{theorem}{Theorem}[section]
\newtheorem{lemma}{Lemma}[section]
\newtheorem{proposition}{Proposition}[section]

\theoremstyle{definition}
\newtheorem{definition}{Definition}[section]

\theoremstyle{remark}

\crefname{theorem}{Theorem}{Theorems}
\crefname{lemma}{Lemma}{Lemmas}
\crefname{proposition}{Proposition}{Propositions}
\crefname{corollary}{Corollary}{Corollaries}
\crefname{assumption}{Assumption}{Assumptions}
\crefname{definition}{Definition}{Definitions}
\crefname{example}{Example}{Examples}
\crefname{remark}{Remark}{Remarks}

\begin{document}

\title[Degenerate control Navier-Stokes]
{
Global approximate controllability for the Navier-Stokes equations with finite-dimensional localized forces.}

\author[R. Buffe]{Rémi Buffe}
\address{Université de Lorraine, CNRS, Inria, IECL, F-54000 Nancy, France.}
\email{remi.buffe@univ-lorraine.fr}

\author[A. Duca]{Alessandro Duca}
\address{Université de Lorraine, CNRS, Inria, IECL, F-54000 Nancy, France.}
\email{alessandro.duca@inria.fr}

\author[H. Parada]{Hugo Parada}
\address{Université de Lorraine, CNRS, Inria, IECL, F-54000 Nancy, France.}
\email{hugo.parada@inria.fr}
\thanks{This project is funded by the Agence Nationale de la Recherche by the QuBiCCS project (ANR-24-CE40-3008).  R. Buffe is also funded by Agence Nationale de la Recherche by the COINS project (ANR-26-CE40-7933-01)}

\begin{abstract}
The aim of this work is to prove the small-time global approximate controllability of the incompressible Navier--Stokes equations on the torus $\T^d$ with $d=2,3$ by means of forces that are supported in an arbitrary nonempty open set and take values in a finite-dimensional space of time-independent profiles. Our result gives a positive answer on the torus to a problem raised by Agrachev \cite[Section~7]{Agr14}. The control space is explicit and it is spanned by a finite number of profiles all supported in a small ball: $8$  in dimension two and $24$ in dimension three. The proof combines the Agrachev--Sarychev saturation method in the form developed by Shirikyan with global controllability results for localized controls obtained through Coron's return method. The key ingredient is a local saturation property obtained by the following observation:  on the torus the Leray projection commutes with derivatives and maps radial vector fields to zero. This idea makes the projected nonlinearity explicit on suitable families of localized profiles. \end{abstract}

\maketitle

\section{Introduction}
\label{sec:intro}
\subsection{Main result}

%
%
%
The aim of this work is to answer the following question: are the Navier--Stokes equations on $\T^d$, $d=2,3$, globally approximately controllable by forces that are both localized and degenerate? More precisely, we consider the system
\begin{equation}
\label{eq:NS}
\begin{cases}
\partial_t u -\Delta u +(u\cdot \nabla)u +\nabla p= \mathbf{1}_{\omega}f,& (t,x)\in (0,T)\times \T^d,\\
\Div(u)=0,&(t,x)\in (0,T)\times \T^d,\\
u(0,\cdot)=u_0,&x\in  \T^d,
\end{cases}
\end{equation}
where $\omega \subset \T^d$ is an arbitrary nonempty open set and the control $f$ belongs to $L^{\infty}(0,T;G)$, with $G \subset C_{0}^\infty(\omega)^d$ a finite-dimensional space of fixed profiles supported in $\omega$. Here, the control is localized since it acts only in $\omega$, and degenerate since at each time it is a linear combination of finitely many profiles. In this work, we prove that system \eqref{eq:NS} is small-time globally approximately controllable for a suitable and explicit choice of $G$.

\medskip

Before presenting the main result of this work, we introduce the classical Leray orthogonal projection $\P$ from $L^2(\T^d)^d$ onto 
\begin{equation}\label{def:H}
 H := \{ u\in L^2(\T^d)^d,\; \Div(u) =0 \}.
\end{equation}
It is well-known that 
\begin{equation}\label{def:Hperp}
H^\perp =\{ \nabla p,\; p\in H^1(\T^d)\}
\end{equation}
and, due to the absence of the boundary, the Leray projection $\P$ commutes with derivatives. We also set 
\begin{equation}\label{def:V}
 V_i:=H\cap H^i(\T^d)^d, \qquad i=1,2.
\end{equation}

\medskip

We are finally ready to introduce the definition of small-time global approximate controllability we use in this article.
\begin{definition}
We say that \eqref{eq:NS} is globally approximately controllable in time $T>0$ with controls in $L^\infty (0,T;G)$ if for any $u_0, u_T \in V_1$ and any $\varepsilon>0$ there exists $f\in L^\infty (0,T;G)$ such that $\eqref{eq:NS}$ has a unique strong solution $u$ satisfying
\[\|u(T)-u_T\|_{V_1}\leq \varepsilon.\]
\end{definition}

\noindent Our main result is as follows.
\begin{theorem}
\label{th:main}
    Let $\omega\subset \T^d$, $d=2,3$, be a nonempty open subset.  There exists a finite-dimensional space $G\subset C^\infty_0(\omega)^d$ such that, for any $T>0$, the Navier-Stokes equation \eqref{eq:NS} is globally approximately controllable with controls $f\in L^\infty(0,T;G)$.
\end{theorem}
\Cref{th:main} gives a positive answer to the question raised by Agrachev in \cite[Section~7]{Agr14}. In our construction the space $G=G_{dD}$ is defined explicitly in \eqref{eq:DefOfG2} or \eqref{eq:DefOfG3} for $d=2$ and $d=3$ respectively.
The solutions of the problem \eqref{eq:NS} for $T>0$ are considered in $X_T:=C([0,T];V_1)\cap L^2(0,T;V_2)$. Applying the Leray projection $\P$ to \eqref{eq:NS}, we obtain the equivalent formulation
\begin{equation}
\label{eq:projected-NS}
\partial_t u-\Delta u +\mathsf Q(u)=\eta, \qquad u(0)=u_0,
\end{equation}
where $\eta=\P(\mathbf 1_\omega f)$ and $\mathsf Q(u)$ is understood as \eqref{eq:Q-B} for $u \in V_2$. Given $T>0$, $u_0\in V_1$ and $\eta\in L^2(0,T;H)$, we say that $u\in X_T$ is a strong solution of \eqref{eq:projected-NS} if $\partial_t u\in L^2(0,T;H)$ and \eqref{eq:projected-NS} holds for a.e $t\in (0,T)$. Using \eqref{def:Hperp}, $u$ is a strong solution of \eqref{eq:projected-NS} with $\eta=\P(\mathbf 1_\omega f)$ if and only if there exists a pressure $p$ such that the pair $(u,p)$ satisfies \eqref{eq:NS}, in such a case we say that $u$ is a strong solution of \eqref{eq:NS}. 

\medskip

\subsection{Strategy of the proof}

We define, for $f,g\in C^\infty(\T^d)^d$,
\begin{equation}
\label{eq:Q-B}
    \mathsf Q (f) = \P (( f\cdot\nabla )f),\quad \mathsf B(f,g) = \P ((f\cdot \nabla) g + (g\cdot \nabla )f),
\end{equation}

Let $E_0 \subset H\cap C^\infty(\T^d)^d$ be a finite-dimensional subspace of $L^2(\T^d)^d$. For $j\geq0$, we define $E_{j+1}$ as the largest finite-dimensional subspace contained in
\begin{equation*}
 \widetilde E_{j+1} = \{ f_0 - \sum_{k=1}^m \mathsf Q(f_k),\; m\in\N, \ f_0,\dots,f_m\in E_j\}.
  \end{equation*}
  This is well-defined because $\widetilde E_{j+1}$ is a convex cone. We therefore set $E_{j+1}=\mathcal{F}(E_{j})=(\widetilde E_{j+1})\cap (-\widetilde E_{j+1})$. We define
  \begin{equation}\label{eq:satured_spaces}
  E_\infty := \bigcup_{k=0}^{+\infty} E_k,\quad \widetilde E_\infty := \bigcup_{k=0}^{+\infty} \widetilde E_k.
  \end{equation}
Note that $\mathsf Q$ maps $H\cap C^\infty(\T^d)^d$ into itself, thus $E_j \subset H\cap C^\infty(\T^d)^d$ for all $j\geq 0$. Also, $E_j \subset E_{j+1}$.

\medskip
 
Our first observation is a consequence of \cite[Propositions 3.1 and 3.2]{Armen_3D} and is the following. If $E_1=\mathcal{F}(E_0)$ is the saturated space issued from $E$, approximate controllability with controls in $E$ and with controls in $E_1$ are equivalent, see also \cite[Theorem 2.4 and Introduction]{Armen_3D}. Namely
\begin{proposition}
\label{prop:E_0_to_E_1}
Let $d=2,3$, $T>0$, $E\subset H\cap C^\infty(\T^d)^d$ a finite-dimensional space and $E_1=\mathcal{F}(E)$. Let $u_0\in V_1$ and $\eta_1\in L^{\infty}(0,T;E_1)$ such that \eqref{eq:projected-NS} has a unique strong solution $u\in X_T$ with $\eta=\eta_1$. Then, for all $\delta>0$, there exists $\eta\in L^{\infty}(0,T;E)$ such that \eqref{eq:projected-NS}  has a unique strong solution $v\in X_T$ with $v(0)=u_0$ and $\|v(T)-u(T)\|_{V_1} \leq \delta$.
\end{proposition}

For $d=3$, this proposition is deduced by combining \cite[Propositions 3.1 and 3.2]{Armen_3D} (see also \cite[Theorem 2.4]{Armen_3D}). The results are proven in \cite{Armen_3D} in a bounded domain of $\R^3$, but also works in $\T^3$. For $d=2$, the same nonlinear estimates hold, thus the arguments are also valid, see \cite[Introduction]{Armen_3D} and \cite{AS05,AS06}. This is a very nice interpretation of the Agrachev-Sarychev method for additive control of nonlinear PDEs \cite{AS05,AS06}. Regarding this result, our observation is quite simple, it is enough to control \eqref{eq:NS} with controls in $E_N$ for sufficiently large $N$. Next, we use the well-known approximate controllability result with localized controls (not of finite dimension), for Navier-Stokes systems:
\begin{theorem}
\label{th:retour}
Let $d=2,3$, $\omega\subset\T^d$ a nonempty open set and $T>0$. For all $u_0, u_T \in V_1$ and $\eps>0$ there exists a control $f\in L^2(0,T;L^2(\T^d)^d)$ with $\supp (f)\subset [0,T]\times\omega$ such that \eqref{eq:NS} has a unique strong solution satisfying $\|u(T)-u_T\|_{V_1}\leq \eps$.
\end{theorem}
The previous result is obtained using Coron's return method and is due to Coron and Fursikov for two-dimensional boundaryless manifolds \cite{Coron_Fursk_2D} and to Fursikov and Imanuvilov \cite{fursikov1999exact} for $\T^d$, $d=2,3$.  This result is well known in the control community, but it is not explicitly stated in the way it is used in this paper. For the sake of completeness we provide a proof (using results from \cite{fursikov1999exact}) in \Cref{sec:app_retour}.\medskip

The last part of our construction is to observe that with a local saturation property, it is enough to approximate the control given by \Cref{th:retour} by using our saturating spaces. To be more precise, let us define this property. For $G\subset C_0^\infty(\omega)^d$, the space $\P G$ is contained in $H\cap C^\infty(\T^d)^d$, because $\P$ commutes with differentiation. 
\begin{definition}
\label{def:local_sat}
We say that a finite-dimensional space $E_0 \subset H\cap \P C_0^\infty(\omega)^d$ is locally saturating in a nonempty open subset $\omega'\subset\T^d$, if 
\[\{\P u, u \in C_0^\infty(\omega')^d\}\subset \overline{E_\infty}^H.\]
\end{definition}
Then, the following continuity results with respect to the source term for the Navier-Stokes equations yield the sought controllability result. 
\begin{theorem}
\label{th:continuity-2D}
Let $d=2$ and $T>0$. For all $u_0\in V_1$ and $\eta \in L^2(0,T;H)$, \eqref{eq:projected-NS} has a unique strong solution $u\in X_T$. Moreover, the map $(u_0,\eta)\mapsto u$ is continuous from $V_1\times L^2(0,T;H)$ to $X_T$.
\end{theorem}
This result is classical, see for instance \cite[Theorem V.2.1]{BoyerFabrie}, \cite[Theorem 3.2]{Temam}. In our geometry and for functions with nonzero mean, see \cite[Chapter II, Theorem 7.4 and Remark 7.2]{FMRT01}.


\begin{theorem}
\label{th:continuity-3D}
Let $d=3$, $T>0$, $(u_0,\Hat{\eta})\in V_1\times L^2(0,T;H)$ such that \eqref{eq:projected-NS} has a unique strong solution $\hat{u}\in X_T$ with data $(u_0,\Hat{\eta})$. There exist $C,\delta>0$ depending only on $T$ and $\|\Hat{u}\|_{X_T}$ such that for all $\eta \in L^2(0,T;H)$ with $\|\Hat{\eta}-\eta\|_{L^2(0,T;H)}\leq \delta$,  \eqref{eq:projected-NS} has a unique strong solution $u\in X_T$ with data $(u_0,\eta)$ and
\[\|\Hat{u}-u\|_{X_T} \leq C \|\Hat{\eta}-\eta\|_{L^2(0,T;H)}.\]
\end{theorem}
This result is given in \cite[Theorem 1.8]{Armen_3D} with $E=\{0\}$ and $v=0$, proved there for a bounded domain $D\subset \R^3$. The proof for $\T^3$ follows similar lines and, for the sake of completeness is given in \Cref{sec:app_WP_3D}. \smallskip

With this in hand, \Cref{prop:E_0_to_E_1} and \Cref{th:retour,th:continuity-2D,th:continuity-3D} yield the following result.
\begin{theorem}
\label{th:local_sat_global_control}
Let $d=2,3$, $\omega\subset\T^d$ a nonempty open subset and $G\subset C_0^\infty(\omega)^d$ a finite-dimensional space. Suppose that $E_0:=\P G$ is locally saturating in some nonempty open set $\omega'\subset \T^d$. Then, for all $T>0$, \eqref{eq:NS} is globally approximately controllable in time $T$ with controls in $L^\infty(0,T;G)$.
\end{theorem}
Finally, our main result \Cref{th:main} is a consequence of \Cref{th:local_sat_global_control} and the following saturation result. We shall denote by $B(R)$ the open ball in $\R^d$ centered at the origin and of radius $R>0$.
\begin{theorem}
\label{th:local_saturation}
Let $G:=G_{2D}$ be given by \eqref{eq:DefOfG2} if $d=2$ and $G:=G_{3D}$ be given by \eqref{eq:DefOfG3} for $d=3$. Then $E_0=\P G$ is locally saturating in $B(R/16)$.
\end{theorem}

\subsection{Construction of the profiles}
We introduce the controls we use in this article.  Let $\omega$ be any nonempty open subset of $\T^d$. Assume, without loss of generality, that $\T^d$ is identified with $(-\pi,\pi)^d$ and $0\in\omega$. Take $0 < R\leq 1$ (recall that in that case $B(R)\subset\T^d$) sufficiently small such that $B(R)\subset \omega$. In the two-dimensional case, we consider
\begin{equation}\label{eq:DefOfG2}
G_{2D} = \Span\{f_1,f_2,h,q_1,q_2,r, \Phi e_1,\Phi e_2 \},
\end{equation}
where $f_j(x)=\nabla^\perp(x_j\chi(x))$ with $\chi\in C^\infty_0(B(R))$ radial that satisfies 
\begin{equation}\label{eq:condition_on_chi}
\chi(x)=\begin{cases}
    1 \text{ if }|x|\leq 3R/4 \\
    0 \text{ if } |x|\geq 7R/8,
\end{cases}
\end{equation}
and where $h = \nabla^\perp( e^{-|x|^2}\varphi)$, $q_1 = \nabla^\perp (|x|^2\phi)$, $q_2=\nabla^\perp (|x|^4\phi)$, and $r=\nabla^\perp \Phi$ with 
\begin{equation}\label{eq:supportsofphi}\phi\in C^\infty_0(B(R/8)),\; \phi=1\text{ on }B(R/16) \text{ and } \varphi\in C^\infty_0(B(3R/4)),\; \varphi=1\text{ on }B(R/8),
\end{equation}
are radial functions, and $\Phi\in C^\infty_0(B(R/16))$ is any radial function with 
\begin{equation}\label{eq:nonzeromeanvalue}
\int_{B(R/16)} \Phi(x)dx \neq 0.
\end{equation} 
In the three-dimensional case, we use more controls. Actually, our aim is to mimic what we do in the two-dimensional case, by considering
\begin{equation}\label{eq:DefOfG3}
G_{3D} = \Span\{f_{ij},h_j,q_{1j},q_{2j},r_j, \Phi e_j,\text{ with } i,j\in\{1,2,3\} \},
\end{equation}
where $f_{ij}(x)=\curl(x_j\chi(x)e_i)$, with $\chi\in C^\infty_0(B(R))$ radial that satisfies \eqref{eq:condition_on_chi}, and where $h_j = \curl( e^{-|x|^2}\varphi e_j)$, $q_{1j} = \curl (|x|^2\phi e_j)$, $q_{2j}=\curl (|x|^4\phi e_j)$, and $r_j=\curl (\Phi e_j)$ with $\varphi,\phi,\Phi$ satisfying \eqref{eq:supportsofphi} and \eqref{eq:nonzeromeanvalue} as above.

\subsection{Some related results}
Controllability of the Navier-Stokes and Euler equations has attracted the attention of the research community since the problems stated by J.-L Lions in \cite{Lions91}. In the case of a spatially localized control, local exact controllability to trajectories of the Navier-Stokes equations with a control supported in a nonempty open subset has been obtained in \cite{Ima01,FGIP04}, see also \cite{fursikov1999exact} and the references therein. For control results with fewer components we mention \cite{CG09,CL14,FGIP06}.  For global results, Coron's return method is a powerful technique, global exact controllability of the 2D Euler equations was studied in \cite{Coron93,Coron96} and extended to the 3D case in \cite{Glass_3D} and to the Navier–Stokes equations with the Navier slip boundary conditions in \cite{Coron96NS}, see also \cite{Coron07}. Global exact controllability of Navier-Stokes equations with localized control in two-dimensional boundaryless manifolds is proved in \cite{Coron_Fursk_2D} and in \cite{fursikov1999exact} over $\T^d$, $d=2,3$. In the case of Navier-slip with friction boundary conditions we have the works \cite{CMS20,CMSZ19} and \cite{chapouly2009global} for the case without friction. All these results use controls belonging to an infinite-dimensional space. We also mention \cite{Ris26,NR25b} where approximate controllability of Boussinesq system was obtained with a localized control acting only on the temperature.\smallskip

In the case of degenerate controls, Agrachev and Sarychev introduced in \cite{AS05,AS06} a method based on geometric control theory to show global approximate controllability of $2D$ Navier-Stokes and Euler equations in $\T^2$, with controls that take values in a finite-dimensional space generated by some low Fourier frequencies. Saturating sets based on Fourier modes were characterized in \cite{HM06}, in the setting of ergodicity of stochastic Navier-Stokes equations. This framework has been extended to several settings, without being exhaustive we mention: Navier-Stokes in $\T^3$ \cite{Armen_3D,Shi07}, 3D incompressible and compressible Euler equations \cite{Ners10,Ners11}, rectangles and cylinders with Lions boundary conditions \cite{Rodrigues2006,PhanRodrigues2019,Phan2021}. In \cite{nersesyan2021proof}, global approximate controllability of Navier-Stokes equations posed in $\T^3$ has been shown using the return method and a linear test. We also mention \cite{Shi18} for a presentation of Agrachev-Sarychev method on Burgers equation and \cite{Rodrigues2007} for a study in compact manifolds.\smallskip

If we now consider a control that is both localized and degenerate, the global approximate controllability for Navier-Stokes equation posed in $\T^d$, $d=2,3$ was proposed as an open problem in \cite[Section 7]{Agr14}, since then some advances have been made on this problem. In \cite{NR25}, the authors showed global approximate controllability of Navier-Stokes equations in $\T^2$, with controls supported in $\omega$ any open region of $\T^2$ containing two cuts $\mathcal{C}_1,\mathcal{C}_2$ such that $\T^2\setminus(\mathcal{C}_1\cup \mathcal{C}_2)$ is simply connected, moreover the force depends on 4 scalar controls and profiles depending on time, while the problem proposed in \cite{Agr14} asks for time-independent profiles. For Boussinesq equation posed in $\T^2$ this question was already solved in \cite{Ris25}, we also mention \cite{Ner24} where a localized and degenerate control problem for Ginzburg-Landau equation is studied. As mentioned in \cite{Phan2021,PhanRodrigues2019} the existence of saturating sets composed of localized functions was an open problem except for Burgers equation studied in \cite{PR15}, but for this equation global approximate controllability fails for a control localized in an open subset \cite{FI95,Diaz96}. For Navier-Stokes equations (or Euler), the pressure plays a role as a nonlocal control, for instance if in \eqref{eq:NS} the control $f$ is localized in $\omega$, then the control $\eta=\P(\mathbf{1}_\omega f)$ is not necessarily localized for \eqref{eq:projected-NS}.\smallskip

The objective of this article is to give explicit families of control profiles ensuring small-time global approximate controllability of Navier-Stokes equation posed in $\T^d$, $d=2,3$.

\subsection{History and heuristics of the paper}\label{heuristic}
We believe that this section could help the reader to understand how we arrived at the ideas of this article. 
In our previous works \cite{BDP26,BDP26_nash}, we studied saturation methods for additive and bilinear controls in abstract settings. There, we identified that working with trigonometric functions to prove the saturation property is not really necessary, while saturation (density of the saturation spaces) can be proved by using algebra properties of the generated spaces and invoking the Stone-Weierstrass or Nachbin theorems. In our view, showing the density of the iterated spaces related to the convective nonlinearity $(f\cdot \nabla)f$ should be simpler than the eikonal case $|\nabla f|^2$, even though both are quadratic. In some sense, after showing that we are able to generate both signs, we recover the associated bilinear forms
\begin{equation}
\label{eq:sans_P}
(f\cdot \nabla)g+(g\cdot \nabla)f \qquad \text{ and  } \qquad \langle \nabla f, \nabla g\rangle
\end{equation}
respectively, while in the first one only one function is differentiated. 

\medskip

After the works \cite{BDP26,BDP26_nash}, we wondered whether we could prove localized saturation systems with polynomial nonlinearities. That case is in some sense easier because we do not differentiate the localized functions, therefore no error terms coming from the localization are accumulated. For instance, consider the heat equation
\begin{equation}\label{heatt}\partial_t u -\Delta u +u^3=\mathbf{1}_{\omega}f.\end{equation}
Mimicking the analysis done in \cite{BDP26}, one can see that if $f \in E$ (a finite-dimensional space), the nonlinearity allows one to generate the full algebra of polynomials of functions in $E$. Thus $f$ ``can be replaced'' by any function in the closure of the saturated spaces. The problem therefore reduces to two natural questions. Does a localized but infinite-dimensional control exist? Can such a control be approximated by elements of the saturated spaces? 
A positive answer to both questions yields controllability with finite-dimensional and localized forces.

\medskip 

In the case of the heat equation \eqref{heatt}, however, the answer to the first question is negative since global approximate controllability with localized controls fails. Indeed, the strongly dissipative cubic term leads to an a priori bound for the solution away from $\omega$. The bound is independent of the initial datum and of the control (a Keller--Osserman type estimate), so that targets taking large values far from $\omega$ cannot be approximately reached (see \cite{Henry78,FPZ95}). With the opposite sign on the nonlinearity $-u^3$, the obstruction comes instead from blow-up phenomena (see for instance \cite{FCZ00}).

\medskip

We then realized that, for PDEs with polynomial nonlinearities, local saturation makes it possible to replace a localized control by a localized and degenerate one, but only when such a localized control exists. This is precisely the case of the Navier--Stokes equations, for which global approximate controllability with localized controls is known, thanks to Coron's return method \cite{Coron_Fursk_2D,fursikov1999exact}.
%
Shortly afterwards, we found the works of Phan, Rodrigues and Shirikyan \cite{PR15,shirikyan2016global}, where this imitation principle had already been identified. For instance, in \cite{PR15} localized saturated families were obtained for 1D Burgers equation, but this cannot be used to prove global controllability with localized and degenerate control because global approximate controllability with localized control for 1D Burgers equation is known to be false \cite{Diaz96,FI95}. At first glance, we were surprised that ``the 1D version'' of the Agrachev problem has a negative answer, while in 2D and 3D it is expected to be true, that is, the pressure plays a very important role. \medskip

With that in hand, we made some computations to see if we could saturate locally for the Navier-Stokes equations. First, we can easily construct saturation families for the convective nonlinearity \eqref{eq:sans_P}, using localized polynomial functions. Sadly, the real nonlinearity of the Navier-Stokes equation is given by $\P((f\cdot\nabla)f)$. Here, we explored different directions. 

\begin{enumerate}[leftmargin=2em, rightmargin=2em]

\medskip

    \item One of them (which we do not consider in this work) is to consider the penalized Navier-Stokes system.
\[\begin{cases}
\partial_t u -\Delta u +(u\cdot \nabla)u -\tfrac{1}{\eps}\nabla \Div u= \mathbf{1}_{\omega}f,& (t,x)\in [0,T]\times \T^d\\
\Div(u)=-\eps p,&(t,x)\in [0,T]\times \T^d
\end{cases}\]
In this case, the Leray projection disappears and nonlinearity is just $(f\cdot\nabla)f$ (the one that we know how to saturate locally). Nevertheless, constructing a saturated control for this system gives a control that could depend on the penalization $\eps$ in a non-explicit way. 

\medskip

\item  The second one, which is developed in this paper, relies on the fact that the Leray projection commutes with derivatives on the torus and its action is explicit on suitable families of functions. In particular, radial vector fields are gradients and are therefore mapped to zero by $\P$ (see \eqref{eq:projection_of_gradients_equal_0}). As in our previous works, it is then enough to find an ``algebra-like'' family contained in the saturated spaces.
\end{enumerate}

\medskip
While writing this paper, we were informed by some colleagues from the fluid control community that a proof of the Agrachev problem for Navier-Stokes (obtained using LLMs) had been circulating for some months. As we do not have access to this manuscript, we do not know if the ideas of that proof are related/same/different to the ones presented here. 

\subsection*{AI declaration}

Claude Opus 5.5 (Anthropic) was used only to check grammar and improve the presentation of the manuscript. All mathematical content was produced and verified by the authors, who take full responsibility for the text. 

\section{Proof of our main control result}
In this section, we prove \Cref{th:local_sat_global_control} and then \Cref{th:main}. We start by introducing some notation. 

\subsection{Notation and general definitions}
In what follows, we shall write $e_j$ the unit vectors of the canonical basis and use the convention
\[\nabla^\perp= \begin{pmatrix} \partial_2 \\ -\partial_1 \end{pmatrix}.\]
Let $R>0$, we recall that $B(R)$ denotes the open ball in $\R^d$ centered at the origin of radius $R.$
 \begin{definition}\label{def:radial_vector_field}
We say that $\psi\in C_0^\infty(B(R))$ is a radial function if there exists a function $\widetilde{\psi}\in C^\infty([0,R^2))$ with compact support such that
\[\psi(x) = \widetilde{\psi}(|x|^2),\quad x\in B(R).\]
Similarly, we say that $f\in C_0^\infty(B(R))^d$ is a radial vector field if there exists a function $g\in C^\infty([0,R^2))$ with compact support such that
     \[
     f(x) = g(|x|^2) x,\quad x\in B(R).
     \]
 \end{definition}
 Recall that every smooth radial vector field $f$ is a gradient vector field; this implies in particular
 \begin{equation}\label{eq:projection_of_gradients_equal_0}
 \P(f)=0.
 \end{equation}
 This property shall be crucial in what follows. Throughout the article, all orthogonal complements are taken in the Hilbert space $H$, that is for $E$ a subspace of $H$, 
 \[
 E^{\perp}=\{z\in H,\; \langle z, w\rangle_{H} =0,\; \forall w\in E\}.
 \]
 We also introduce some notation. We shall write
 \[
 \curl_2\begin{pmatrix} V_1 \\ V_2 \end{pmatrix} = \partial_1 V_2 - \partial_2 V_1, \quad \curl_3\begin{pmatrix} V_1 \\ V_2 \\V_3\end{pmatrix} = \begin{pmatrix}
 \partial_2 V_3 - \partial_3 V_2 \\  \partial_3 V_1 - \partial_1 V_3 \\ \partial_1 V_2 - \partial_2 V_1
 \end{pmatrix}.
 \]
 When no ambiguity is possible, we simply write $\curl.$ We shall deduce three-dimensional results from two-dimensional ones, by using the classical relation
 \[
 \curl_3\begin{pmatrix} 0 \\ 0 \\V_3\end{pmatrix} = \begin{pmatrix} \nabla^\perp_{1,2}V_3\\ 0\end{pmatrix}
 \]
 and all the corresponding permutations with respect to the three variables. Finally, $\D$ denotes the symmetric gradient, that is
 \[\D = \tfrac{1}{2}(\nabla+\nabla^T).\]

\subsection{Proof of \texorpdfstring{\Cref{th:local_sat_global_control}}{Theorem \ref{th:local_sat_global_control}}}
Let $d=2,3$, $\omega\subset\T^d$ a nonempty open subset and $G\subset C_0^\infty(\omega)^d$ such that $E_0=\P G$ is locally saturating in some open subset $\omega'\subset\T^d$. It is enough to show that for all $u_0,u_T\in {V_1}$, $\eps>0$, there exists $\eta\in L^\infty(0,T;E_0)$ such that \eqref{eq:projected-NS} has a unique strong solution satisfying $\|u(T)-u_T\|_{V_1} \leq \eps$. Let $u_0,u_T\in {V_1}$ and $\eps>0$.\smallskip

\paragraph{Step 1} Applying \Cref{th:retour} with $\omega'\subset\T^d$, there exists $f\in L^2(0,T;L^2(\T^d)^d)$ with $\supp(f)\subset [0,T]\times\omega'$ such that \eqref{eq:NS} has a unique strong solution $\Hat{u}\in X_T$   satisfying 
\[\|\Hat{u}(T)-u_T\|_{V_1} \leq \dfrac{\eps}{2}.\] 
Let $\Hat{\eta}=\P f\in L^2(0,T;H)$, thus $\Hat{u}\in X_T$ is the strong solution of \eqref{eq:projected-NS} with control $\Hat{\eta}$. Since $f(t)\in L^2(\T^d)^d$ for a.e $t\in (0,T)$, there exists $(f_k)\subset C_0^\infty(\omega')^d$ such that $f_k\longrightarrow f$ in $L^2(\T^d)^d$, therefore $\P f_k\longrightarrow \P f$ in $H$ and $\P f_k\in \overline{E_\infty}^H$, thus $\Hat{\eta}=\P f\in \overline{E_\infty}^H$. Using that $(E_j)$ is increasing, that $L^\infty(0,T;E_N)$ is dense in  $L^2(0,T;E_N)$, and the local saturation property, we can find $\eta^N \in L^\infty(0,T;E_N)$ such that $\eta^N \longrightarrow \Hat{\eta}$ in $L^2(0,T;H)$, when $N\to \infty$.\smallskip

\paragraph{Step 2} In the case $d=2$, by \Cref{th:continuity-2D}, the strong solution $u^N$ of \eqref{eq:projected-NS} associated with $\eta^N$ exists and satisfies $u^N \longrightarrow \Hat{u}$ in $X_T$, when $N\to \infty$. Similarly, for $d=3$ \Cref{th:continuity-3D} applied to $\Hat{u}$, ensures the same conclusion, where $u^N$ exists for $N$ large enough. In summary, we can find $N$ large enough, such that $\|u^N (T)-\Hat{u}(T)\|_{V_1} \leq \tfrac{\eps}{4}$ ensuring  
\[\|u^N (T)-u_T\|_{V_1} \leq \dfrac{3\eps}{4}.\]

\paragraph{Step 3 (From $E_N$ to $E_0$):} If $N=0$, we conclude the proof. In the other case, applying \Cref{prop:E_0_to_E_1}, with $E=E_{N-1}$, $E_1=E_N$, $\eta_1=\eta^N$, $\delta=\tfrac{\eps}{4N}$, we find $\eta^{N-1}\in L^\infty(0,T;E_{N-1})$ and an associated strong solution of \eqref{eq:projected-NS} $u^{N-1}\in X_T$ with $u^{N-1}(0)=u_0$ such that  $\|u^{N-1}(T)-u^{N}(T)\|_{V_1} \leq \tfrac{\eps}{4N}$. Iterating this argument, we get 
\[\|u^0 (T)-u_T\|_{V_1} \leq \|u^N (T)-u_T\|_{V_1}+\sum_{k=1}^{N}\|u^{k}(T)-u^{k-1}(T)\|_{V_1} \leq \eps. \qed\]

\subsection{Proof of \texorpdfstring{\Cref{th:main}}{Theorem \ref{th:main}}}
Let $x_0\in\omega$ and $0<R\leq 1$ such that $B(x_0,R)\subset\omega$. Since \eqref{eq:NS} is invariant under translations and $\P$ commutes with the translations, we can suppose that $x_0=0$. Thus, by \Cref{th:local_saturation} $E_0=\P G$, where G is defined by \eqref{eq:DefOfG2} if $d=2$  and  by \eqref{eq:DefOfG3} if $d=3$, is locally saturating in $B(R/16)$. \Cref{th:local_sat_global_control} concludes the proof. \qed

 \section{The two-dimensional case}
 Here we establish the saturation property in the case $d=2$.

 \subsection{Properties of the saturation map}
 We begin with some useful computations.
 \begin{lemma}\label{lem:computation_of_Q(f)}
     Let $\psi \in C^2(\T^2),$ and consider $f=\nabla^\perp \psi.$ Then
     \[
     (f\cdot\nabla )f = -\Delta\psi \nabla\psi +\tfrac{1}{2} \nabla|\nabla \psi|^2.
     \]
     In particular,
     \[
     \mathsf Q(f) = -\P(\Delta\psi \nabla\psi ).
     \]
 \end{lemma}\begin{proof}
 The proof of the first claim follows from straightforward computations. The second claim follows from \eqref{def:Hperp}.
 \end{proof}
 \begin{lemma}\label{lem:sumoverderivativeprojectionequalszero}
For any $n\in\N$, for any $\alpha\in\N^d$ with $|\alpha|=n$, there exists $c_\alpha>0$ (independent of $f_j$) such that
     \[
     \sum_{|\alpha|=n} c_\alpha\P ((\partial^\alpha f_1 \cdot \nabla)\partial^\alpha f_2 )=0,
     \]
      for any $f_j$ of the form $f_j=\nabla^\perp\psi_j $ with $\psi_j\in C^\infty_0(B(R))$ radial functions.
 \end{lemma}
 \begin{proof}
     We proceed by induction. When $n=0$, by straightforward computations $(f_1 \cdot \nabla)f_2$ is a radial vector field. Indeed, from \cref{def:radial_vector_field}, there exist smooth functions $\widetilde\psi_j$ such that $\psi_j(x) = \widetilde \psi_j(|x|^2).$ We thus compute 
     \begin{equation}\label{eq:computation_of_gradperp_into_the_nonlinearity}
    ( \nabla^\perp \psi_1\cdot\nabla) \nabla^\perp\psi_2 = -4x \widetilde\psi'_1\widetilde\psi'_2,
     \end{equation}
     which is a radial vector field.
     From \eqref{eq:projection_of_gradients_equal_0}, initialization holds. Now, assume that the property holds for some $n\in\N.$ Then,
     \begin{align*}
     0 &= \Delta  \sum_{|\alpha|=n}c_\alpha \P ((\partial^\alpha f_1 \cdot \nabla)\partial^\alpha f_2 ) \\ 
     &=   \sum_{|\alpha|=n}c_\alpha \P ((\partial^\alpha (\Delta f_1)  \cdot \nabla)\partial^\alpha f_2 )+  2 \sum_{|\alpha|=n}\sum_{k=1}^d c_\alpha\P ((\partial^\alpha \partial_kf_1 \cdot \nabla)\partial^\alpha \partial_k f_2 )+   \sum_{|\alpha|=n}c_\alpha\P ((\partial^\alpha f_1 \cdot \nabla)\partial^\alpha \Delta f_2 ) \\ 
     &=   2\sum_{|\alpha|=n}\sum_{k=1}^d c_\alpha\P ((\partial^\alpha \partial_kf_1 \cdot \nabla)\partial^\alpha \partial_k f_2 ),
     \end{align*}
     by the induction hypothesis. Noticing 
     \[
       \sum_{|\alpha|=n}\sum_{k=1}^d c_\alpha\P ((\partial^\alpha \partial_kf_1 \cdot \nabla)\partial^\alpha \partial_k f_2 ) =   \sum_{|\alpha|=n+1}c_{\alpha+1} \P ((\partial^\alpha f_1 \cdot \nabla)\partial^\alpha  f_2 )
     \]
      for some $c_{\alpha+1}>0$ ends the proof.
 \end{proof}
 \begin{lemma}\label{lem:sum_of_coordinates}
     Let $\psi_j(x)=x_j\chi(x)$, $j=1,2$, where $\chi\in C^\infty_0(B(R))$ is a radial function, and let $f_j=\nabla^\perp \psi_j$. We have
     \[
     \sum_{j=1}^2 \mathsf Q( f_j ) =0,\quad\text{on }\T^2.
     \]
 \end{lemma}
 \begin{proof}
     From \cref{lem:computation_of_Q(f)},
     \[
      \sum_{j=1}^2 \mathsf Q( f_j ) = - \P\sum_{j=1}^2 \Delta \psi_j \nabla \psi_j.
     \]
     After straightforward computations,
     \[
     \nabla \psi_j = e_j\chi + x_j\nabla \chi,\quad \Delta \psi_j=2\partial_j\chi+x_j\Delta\chi,
     \]
     and thus
     \[
     \sum_{j=1}^2 \Delta\psi_j \nabla\psi_j = 2\chi\nabla\chi + x \chi\Delta\chi + 2 (x\cdot\nabla \chi)\nabla\chi + |x|^2(\Delta\chi)\nabla\chi
     \]
     is a gradient vector field, \eqref{eq:projection_of_gradients_equal_0} implies the result.
 \end{proof}
\subsection{Saturation sets}
We recall that $G_{2D}$ is the control space defined in \eqref{eq:DefOfG2}. In what follows, we shall use the following subspace
\begin{equation}\label{eq:zero_div_functions_in_g}
G_{2D,\Div}=\Span\{h,q_1,q_2,r\},
\end{equation}
where the functions $h,q_1,q_2,r$ are defined in \eqref{eq:DefOfG2}. We shall moreover consider 
\[
E_0=\P G_{2D},\]
and the sequence of sets defined in \eqref{eq:satured_spaces}. 
  \begin{proposition}\label{prop:elements_in_Einfty}
      The following holds
      \begin{itemize}
          \item $\mathsf Q(f_j)\in E_\infty$, for any $j\in\{1,\dots,d\},$
          \item $\partial^\alpha g \in E_\infty$, for any $\alpha\in \N^d,$ for any $g\in G_{2D,\Div}.$
           \item $\mathsf B(\partial^\alpha g_1,\partial^\beta g_2) \in E_\infty$, for any $\alpha,\beta\in \N^d$, for any $g_1,g_2\in G_{2D,\Div}.$
      \end{itemize}
        \end{proposition}
        \begin{proof}
        By definition,
        \[
        -\mathsf Q(f_j) \in \widetilde E_\infty,\quad j\in\{1,\dots,d\}.
        \]
        Now, from \cref{lem:sum_of_coordinates}, we have for any $j\in\{1,\dots,d\},$
        \[
        \mathsf Q(f_{j}) = - \sum_{k\neq j} \mathsf Q(f_k) \in \widetilde E_\infty.
        \]
        Thus, $\mathsf Q(f_j) \in E_\infty.$ To prove the second item, let $g\in G_{2D,\Div}$ and recall the polarization identity,
            \begin{equation}\label{eq:polarizationidentity}
            \mp \mathsf B(f_j,\partial^\alpha g)= \mathsf Q(f_j)+\mathsf Q(\partial^\alpha g) - \mathsf Q(f_j\pm\partial^\alpha g).
            \end{equation}
            Let us proceed by induction. For $|\alpha|=0$, it comes from the definition of $E_0$. Assume that $\partial^\alpha g\in E_\infty$ for any $|\alpha|= n$ for some $n\in\N$. Then, by definition
            \[
            -\mathsf Q (\partial^\alpha g) \in \widetilde E_\infty.
            \]
            But from \cref{lem:sumoverderivativeprojectionequalszero}, for any $\alpha\in\N^d$,
            \[
            \mathsf Q (\partial^\alpha g) = -\sum_{\beta\neq \alpha, |\beta|=n} \frac{c_\beta}{c_\alpha} \mathsf Q (\partial^\beta g)\in \widetilde E_\infty.
            \]
            Thus $\mathsf Q(\partial^\alpha g )\in E_\infty$ for any $|\alpha|=n.$
            Hence, the right-hand side of \eqref{eq:polarizationidentity} belongs to $\widetilde E_\infty$, then $\mathsf B(f_j,\partial^\alpha g) \in E_\infty$. Yet, using the fact that $\chi=1$ on $\supp g$,
            \[
            \mathsf B(f_j,\partial^\alpha g) =\eps_j \partial_{3-j}\partial^\alpha g
            \] 
            for some $\eps_j\in\{-1,1\}$, we deduce that $\partial^\alpha g\in E_\infty$ for any $|\alpha|=n+1$. Furthermore, inspecting the proof of the second point, we also proved that for any $g\in G_{2D,\Div}$
            \[
            \mathsf Q (\partial^\alpha g)\in E_\infty.
            \]
              For any $g_1,g_2\in G_{2D,\Div}$, the polarization identity
              \begin{equation*}
            \mp \mathsf B(\partial^\alpha g_1,\partial^\beta g_2)= \mathsf Q(\partial^\alpha g_1)+\mathsf Q(\partial^\beta g_2) - \mathsf Q(\partial^\alpha g_1\pm\partial^\beta g_2)\in \widetilde E_\infty
            \end{equation*}
            proves the last item. 
        \end{proof}
        We state a result that we shall refer to several times.
        \begin{lemma}\label{lem:Condition_d_orthogonalite}For any $z\in E_\infty^\perp$, 
           \[
\curl\Big( (\D z) \partial^\beta q_j\Big)=0, \quad\text{ in }H^{-2}(\R^2),
    \]
    for any $\beta\in\N^2,$ for any $j\in \{1,2\}.$
        \end{lemma}
         
        \begin{proof}
            From \cref{prop:elements_in_Einfty}, we have for any $\alpha,\beta\in \N^d,$
    \[
    \int_{\T^d}  z \cdot \Big((\partial^\alpha h\cdot\nabla )\partial^\beta q_j+(\partial^\beta q_j\cdot\nabla )\partial^\alpha h\Big) \; dx =0.
    \]
    Using integration by parts,
    \[
    \langle \partial^\alpha h, (\D z) \partial^\beta q_j \rangle_{H^1(\R^d),H^{-1}(\R^d)}=0.
    \]
    Now, from \eqref{eq:supportsofphi}, $\partial^\alpha h= \nabla^\perp \partial^\alpha e^{-|x|^2}$ on $\supp q_j\subset B(R/8)$, which ensures
      \[
    \langle(\partial^\alpha e^{-|x|^2}), \curl\Big( (\D z )\partial^\beta q_j\Big)\rangle_{H^2(\R^d),H^{-2}(\R^d)}=0.
    \]
    As derivatives of the Gaussian function generate a dense family in $D(-\Delta+|x|^2)$, and $D(-\Delta+|x|^2)\subset H^2(\R^2)$ continuously, we deduce
    \[
    \curl\Big( (\D z) \partial^\beta q_j\Big)=0,\quad \text{ in }B(R/8).
    \]
        \end{proof}
\begin{lemma}\label{lem:calcul_du_curl}
Let $a\in L^2(\T^2)^2,b\in C^\infty_0(B(R/8))^2$. The following identity holds in $H^{-2}(\R^2)$
\begin{multline*}
2\curl\Big( (\D a)b \Big) = b_1(\partial_{11}a_2-\partial_{12}a_1)+b_2(\partial_{12}a_2-\partial_{22}a_1) \\
+(\partial_2 a_1+\partial_1 a_2)(\partial_1 b_1-\partial_2 b_2)+2\,\partial_2 a_2\,\partial_1 b_2-2\,\partial_1 a_1\,\partial_2 b_1.
\end{multline*}
 
\end{lemma}
   The proof follows from straightforward computations. We obtain a first property satisfied by functions in $E_\infty^\perp$.
        \begin{proposition}\label{prop:curl_equals_zero}
         We have
            \[
            z\in E_\infty^\perp \; \Longrightarrow \; \curl z=0 \text{ on }B(R/16) \text{ in }H^{-1}.
            \]
        \end{proposition}
        \begin{proof}
     
            We first claim that it is sufficient to prove that for any $z\in E^\perp_\infty$, $\curl z = C$ is constant over $B(R/16)$ in $H^{-1}$. Assume that this is the case. Then, by definition for any $Z\in E_\infty$,
            \[
            \int_{\T^d} Z\cdot z\; dx =0.
            \]
            Picking in particular $Z=r$, see \eqref{eq:nonzeromeanvalue}, and an integration by parts yields
            \[
              C\int_{B(R/16)}\Phi \; dx=\langle \Phi,\curl z \rangle_{H^1,H^{-1}} =0.
            \]
            By \eqref{eq:nonzeromeanvalue}, we deduce $C=0$ and \cref{prop:curl_equals_zero} holds. We now prove that $\curl z=C$ on $B(R/16)$ in $H^{-1}(\T^d)$ for any $z\in E_\infty^\perp$. From \cref{lem:Condition_d_orthogonalite}, we have for any $\beta\in \N^d,$
    \[
    \curl\Big( (\D z) \partial^\beta q_1\Big)=0,\quad \text{ in }B(R/8).
    \]
    Now, we use the fact that, on $B(R/16)$, $q_1=2(x_2,-x_1)^T,$ and we deduce from \cref{lem:Condition_d_orthogonalite} along with \cref{lem:calcul_du_curl} with $a=z$ and $b=\partial^\beta q_1$ with $\beta=e_1,e_2,$
    \[
\nabla\curl z = (0,0)^T.
    \]
    We obtain that $\curl z=C$ over $B(R/16)$ and this ends the proof. 
        \end{proof}
Now, we prove the local saturation property in dimension two. Let
\[\mathcal C := \{ \P u,\; u\in C^\infty_0(B(R/16)) \}.\]
            \begin{proof}[Proof of \cref{th:local_saturation}, case $d=2$]
              It is sufficient to prove that 
            \[
              \mathcal C  \subset (E_\infty^\perp)^\perp,
            \]
            that is, for any $\P u\in \mathcal C$ and any $z\in E_\infty^\perp$, 
            \[
            \int_{B(R/16)} u\cdot z\;dx =0.
            \]
            From \cref{prop:curl_equals_zero}, we have that $\curl z=0$ in $H^{-1}$ on $B(R/16).$ Hence, from \cref{lem:calcul_du_curl,lem:Condition_d_orthogonalite} with $a=z$ and $b=\partial^\beta q_2$, we deduce
    \[
    (\partial_2 z_1+\partial_1 z_2)\partial^\beta (\partial_1 (q_2)_1-\partial_2 (q_2)_2)+2\partial_2 z_2\partial^\beta\partial_1 (q_2)_2-2 \partial_1 z_1 \partial^\beta\partial_2 (q_2)_1=0,
    \]
    and as \begin{equation}\label{eq:div-curlsystem}
   \begin{cases}
\Div(z)=0 \\ 
    \curl z=0
   \end{cases} \text{in }B(R/16),
   \end{equation}
   we deduce
      \[
\partial_2 z_1 \partial^\beta (\partial_1 (q_2)_1-\partial_2 (q_2)_2)-\partial_1 z_1 \partial^\beta( \partial_1 (q_2)_2 +\partial_2 (q_2)_1)=0,
    \]
    in $B(R/16).$ Now, using \eqref{eq:supportsofphi}, and combining the cases $\beta=(2,0),(1,1)$, we have
    \[
\partial_1 z_1 = \partial_2 z_1=0 .
    \]
    We thus deduce from \eqref{eq:div-curlsystem} that $z=(c_1,c_2)$ on $B(R/16).$ The fact that $z=0$ on $B(R/16)$ follows from the fact that 
   $ \P \Phi e_1,\P \Phi e_2 \in E_\infty,$ since
    \[
    c_j\int_{\T^2}\Phi(x)dx =0,\quad j=1,2.
    \]
From \eqref{eq:nonzeromeanvalue}, we obtain $c_j=0$ and this ends the proof.
 \end{proof} 
\section{The three-dimensional case}
            Here, we use the same method as in the two-dimensional case by using tensorized computations, to establish the main theorem and the saturation property in the case $d=3$.
 \subsection{Properties of the saturation map}

 \begin{lemma}\label{lem:sumoverderivativeprojectionequalszero3D}
For any $n\in\N$, for any $\alpha\in\N^d$ with $|\alpha|=n$, there exists $c_\alpha>0$ (independent of $f_j$) such that
     \[
     \sum_{j=1}^3\sum_{|\alpha|=n} c_\alpha\P ((\partial^\alpha f_j \cdot \nabla)\partial^\alpha g_j )=0,
     \]
      for any $f_j,g_j$ of the form $f_j=\curl(\psi e_j)$, $g_j=\curl( \Psi e_j)$ with $\psi,\Psi\in C^\infty_0(B(R))$ radial functions.
 \end{lemma}
 \begin{proof}
     We proceed by induction on $|\alpha|$. By definition, there exist smooth functions $\widetilde \psi$ and $\widetilde \Psi$ such that $\psi(x)=\widetilde\psi(|x|^2)$ and $\Psi(x)=\widetilde \Psi(|x|^2).$ When $n=0$, by computations similar to those of the two-dimensional case \eqref{eq:computation_of_gradperp_into_the_nonlinearity}, 
     \[
     (f_1 \cdot \nabla)g_1 = \begin{pmatrix} 0 \\( \nabla_{2,3}^\perp \psi \cdot \nabla_{2,3}) \nabla_{2,3}^\perp \Psi \end{pmatrix}= -4 \widetilde\psi'\widetilde \Psi' \begin{pmatrix} 0 \\ x_2 \\ x_3\end{pmatrix}.
     \] 
     Arguing  similarly in the other directions and summing, we deduce 
        \[
    \sum_j (f_j \cdot \nabla)g_j =-8 x\widetilde \psi'\widetilde \Psi',
     \]
     which is a radial vector field, and thus initialization holds by \eqref{eq:projection_of_gradients_equal_0}. The induction step follows from the same computations as the proof of Lemma \ref{lem:sumoverderivativeprojectionequalszero}.
 \end{proof}
 \begin{lemma}\label{lem:sum_of_coordinates3D}
     Let $\psi_{ij}(x)=x_j\chi(x)e_i$, $i,j=1\dots 3$, where $\chi\in C^\infty_0(B(R))$ is a radial function, and let $f_{ij}=\curl \psi_{ij}$. We have
     \[
     \sum_{i,j=1}^3 \mathsf Q( f_{ij} ) =0,\quad\text{on }\T^3.
     \]
 \end{lemma}
\begin{proof}
   For $j\in\{1,2,3\}$, we set $\psi_j=x_j\chi$, so that $\psi_{ij}=\psi_j e_i$, $f_{ij}=\nabla\psi_j\times e_i$ and
   $\curl f_{ij}=\nabla\partial_i\psi_j-\Delta\psi_j\, e_i$. We compute, by standard formulas,
   \[(f\cdot\nabla)f=\tfrac{1}{2}\nabla|f|^2-f\times\curl f\] 
   and from the triple product formula
   \[(a\times b)\times c=(a\cdot c)b-(b\cdot c)a,\]
   we deduce
   \[
   \mathsf Q(f_{ij}) =\P\big(-\tfrac{1}{2}\partial_i|\nabla\psi_j|^2e_i+\partial_i^2\psi_j\nabla\psi_j
   +\Delta\psi_j\partial_i\psi_je_i-\Delta\psi_j\nabla\psi_j\big).
   \]
   Summing over $i=1,2,3$, the first term yields $-\tfrac{1}{2}\nabla|\nabla\psi_j|^2$ whereas the
   three other terms become $-\Delta\psi_j\nabla\psi_j$, so that
   \[
   \sum_{i,j=1}^3\mathsf Q(f_{ij})=-\P\sum_{j=1}^3\Delta\psi_j\,\nabla\psi_j .
   \]
   As in the proof of \cref{lem:sum_of_coordinates},
   \[
   \sum_{j=1}^3\Delta\psi_j\,\nabla\psi_j=2\chi\nabla\chi + x \chi\Delta\chi + 2 (x\cdot\nabla \chi)\nabla\chi + |x|^2(\Delta\chi)\nabla\chi
   \]
   is a radial vector field. The Leray projection then yields zero.
\end{proof}
\subsection{Saturation sets}
We recall that $G_{3D}$ is the control space defined in \eqref{eq:DefOfG3}. In what follows, we shall use the following subspace
\begin{equation}\label{eq:zero_div_functions_in_g3D}
G_{3D,\Div}=\Span\big\{h_{j},q_{1j},q_{2j},r_{j},\; \text{ where }j\in\{1,2,3\}\big\},
\end{equation}
where the functions $h_j,q_{1j},q_{2j},r_j$ are defined in \eqref{eq:DefOfG3}. We shall moreover consider 
\[
E_0=\P G_{3D},\]
and the sequence of sets defined in \eqref{eq:satured_spaces}. 
  \begin{proposition}\label{prop:elements_in_Einfty3D}
      The following holds
      \begin{itemize}
          \item $\mathsf Q(f_{ij})\in E_\infty$, for any $i,j\in\{1,2,3\},$
          \item $\partial^\alpha g \in E_\infty$, for any $\alpha\in \N^3,$ for any $g\in G_{3D,\Div}.$
           \item $\mathsf B(\partial^\alpha g_1,\partial^\beta g_2) \in E_\infty$, for any $\alpha,\beta\in \N^3$, for any $g_1,g_2\in G_{3D,\Div}.$
      \end{itemize}
        \end{proposition}
        \begin{proof}
        The proof is the same as \cref{prop:elements_in_Einfty}, by summing over $j\in\{1,2,3\}$ and using \cref{lem:sumoverderivativeprojectionequalszero3D} and \cref{lem:sum_of_coordinates3D}.
        \end{proof}
        We now state the counterpart of \cref{lem:Condition_d_orthogonalite}. 
        \begin{lemma}\label{lem:Condition_d_orthogonalite3D}For any $z\in E_\infty^\perp$, 
           \[
\curl\Big(\D z \partial^\beta q_{ij}\Big)=0, \quad\text{ in }H^{-2}(\R^3),
    \]
    for any $\beta\in\N^3,$ for any $i\in \{1,2\},j\in\{1,2,3\}.$
        \end{lemma}
        \begin{proof}
            From \cref{prop:elements_in_Einfty3D}, we have for any $\alpha,\beta\in \N^d,$
    \[
    \int_{\T^d}  z \cdot \Big((\partial^\alpha h_k\cdot\nabla )\partial^\beta q_{ij}+(\partial^\beta q_{ij}\cdot\nabla )\partial^\alpha h_k\Big) \; dx =0,\quad \forall i=1,2,\;j,k=1,2,3.
    \]
    Using integration by parts,
    \[
    \langle \partial^\alpha h_k, \D z \partial^\beta q_{ij} \rangle_{H^1(\R^3),H^{-1}(\R^3)}=0.
    \]
    Now, from \eqref{eq:supportsofphi}, $\partial^\alpha h_k= \curl( \partial^\alpha e^{-|x|^2}e_k)$ on $\supp q_{ij}\subset B(R/8)$, which ensures
      \[
    \langle(\partial^\alpha e^{-|x|^2})e_k, \curl\Big( \D z \partial^\beta q_{ij}\Big)\rangle_{H^2(\R^3),H^{-2}(\R^3)}=0,\quad \forall k =1,2,3.
    \]
As in the two-dimensional case, derivatives of the Gaussian function generate a dense family in $D(-\Delta+|x|^2)$, thus
    \[
    \curl\Big( (\D z) \partial^\beta q_{ij}\Big)=0,\quad \text{ in }B(R/8).
    \]
        \end{proof}
        Here, we state the counterpart of \cref{lem:calcul_du_curl} for the three-dimensional case.
\begin{lemma}\label{lem:calcul_du_curl3D}
Let $a\in L^2(\T^3)^3,b\in C^\infty_0(B(R/8))^3$. The following identity holds in $H^{-2}(\R^3)$
\begin{equation*}
\curl\Big( (\D a)b \Big) = \tfrac{1}{2}(b\cdot\nabla) \curl a + \sum_{i,j,k,\ell=1}^3 \varepsilon_{ijk} \D a_{k\ell} \partial_jb_\ell e_i,
\end{equation*}
 where \[
\varepsilon_{ijk}= \begin{cases}
     1 & \text{if }(i,j,k)\text{ is an even permutation of }(1,2,3) \\
      -1 & \text{if }(i,j,k)\text{ is an odd permutation of }(1,2,3) \\
      0 & \text{if two indexes are equal.}
     \end{cases}
     \]
\end{lemma}
\begin{proof} The $\ell$-th column of $\D a$ is given by 
\[(\D a)e_\ell=\tfrac12(\partial_\ell a+\nabla a_\ell).\]
We deduce that 
\[\curl\big((\D a)e_\ell\big)=\tfrac12\,\partial_\ell\curl a .\]
Writing $(\D a)b=\sum_\ell b_\ell\,(\D a)e_\ell$ and using 
\[\curl(b_\ell V)=b_\ell\curl V+\nabla b_\ell\times V,\]
we finally obtain
\[
\curl\big((\D a)b\big)=\tfrac12\,(b\cdot\nabla)\curl a+\sum_{\ell}\nabla b_\ell\times(\D a)e_\ell.
\]
The last sum can be written as $\sum_{i,j,k,\ell}\varepsilon_{ijk}\,\D_{k\ell}a\,\partial_jb_\ell\, e_i$.
All of the above computations hold in the sense of distributions as $b$ is smooth.
\end{proof}
    We obtain a first property satisfied by functions in $E_\infty^\perp$.
        \begin{proposition}\label{prop:curl_equals_zero3D}
         We have
            \[
            z\in E_\infty^\perp \; \Longrightarrow \; \curl z=0 \text{ on }B(R/16) \text{ in }H^{-1}.
            \]
        \end{proposition}
        \begin{proof}
     
            We first claim that it is sufficient to prove that for any $z\in E^\perp_\infty$, $\curl z = (c_1,c_2,c_3)^T$ is constant over $B(R/16)$ in $H^{-1}$. Assume that this is the case. Then, by definition for any $Z\in E_\infty$,
            \[
            \int_{\T^3} Z\cdot z\; dx =0.
            \]
            Picking in particular $Z=r_j$, see \eqref{eq:nonzeromeanvalue}, and an integration by parts yields for any $j=1,2,3$
            \[
              c_j\int_{B(R/16)}\Phi \; dx=\langle \Phi,(\curl z)_j \rangle_{H^1,H^{-1}} =0.
            \]
            By \eqref{eq:nonzeromeanvalue}, we deduce $c_j=0$ and \cref{prop:curl_equals_zero3D} holds. We now prove that $\curl z=(c_1,c_2,c_3)^T$ on $B(R/16)$ in $H^{-1}(\T^3)$ for any $z\in E_\infty^\perp$. From \cref{lem:Condition_d_orthogonalite3D}, we have for any $\beta\in \N^3,$
    \[
    \curl\Big( (\D z) \partial^\beta q_{1j}\Big)=0,\quad \text{ in }B(R/8).
    \]
    Now, we use the fact that, on $B(R/16)$, $q_{11}=2(0,x_3,-x_2)^T,$ and from \cref{lem:Condition_d_orthogonalite3D} and \cref{lem:calcul_du_curl3D} with $a=z$ and $b=\partial^\beta q_{11}$ where $\beta=e_2,e_3,$
    \[
\partial_3\curl z =\partial_2 \curl z=0.
    \]
    Now we choose $b=\partial^\beta q_{13}$ with $\beta=e_2$ and this yields 
    \[
\partial_1\curl z =0.
    \]
This ends the proof. 
        \end{proof}
Now, we prove the local saturation property in dimension three. Let
\[\mathcal C := \{ \P u,\; u\in C^\infty_0(B(R/16)) \}.\]
            \begin{proof}[Proof of \cref{th:local_saturation}, case $d=3$]
              It is sufficient to prove that 
            \[
              \mathcal C  \subset (E_\infty^\perp)^\perp,
            \]
            that is, for any $\P u\in \mathcal C$ and any $z\in E_\infty^\perp$, 
            \[
            \int_{B(R/16)} u\cdot z\;dx =0.
            \]
            From \cref{prop:curl_equals_zero3D}, we have that $\curl z=0$ in $H^{-1}$ on $B(R/16).$ Hence, from \cref{lem:calcul_du_curl3D,lem:Condition_d_orthogonalite3D} with $a=z$ and $b=\partial^\beta q_{21}$, we deduce
    \[
    \sum_{i,j,k,\ell=1}^3 \varepsilon_{ijk} \D z_{k\ell}\partial_j\partial^\beta (q_{21})_\ell e_i=0.
    \]
  Consider the first coordinate of the above equality, that is $i=1$, with $\beta=2e_1$. It reads
  \[
  \partial_2 z_2+\partial_3z_3=0.
  \]
  Using the fact that $z\in H$, we have $\partial_1 z_1=0$. The second and third coordinate yields
  \[
  \partial_1z_2+\partial_2 z_1=\partial_1z_3+\partial_3 z_1=0.
  \]
  As $\curl z=0,$ we deduce $z_1=c_1$ on $B(R/16).$ Applying \cref{lem:calcul_du_curl3D,lem:Condition_d_orthogonalite3D} with $a=z$ and $b=\partial^\beta q_{22}$ where $\beta=2e_2$, we obtain
  \[
  \begin{pmatrix}
      \partial_1 z_2 \\ \partial_3 z_3 \\ \partial_2 z_3
  \end{pmatrix} = \begin{pmatrix}
     0\\ 0\\0
  \end{pmatrix} \quad \text{ in }B(R/16).
  \]
 We deduce $z_2=c_2$, and as $\curl z =0$ on $B(R/16)$, we obtain that $z_3=c_3$. As $\P\Phi e_j\in E_\infty$, we deduce that
 \[
 c_j\int_{\T^3}  \Phi(x)dx=0.
 \]
 Using \eqref{eq:nonzeromeanvalue}, this ends the proof.
 \end{proof}

\appendix
\crefalias{section}{appendix}
\crefalias{subsection}{appendix}
\section{Proof of \texorpdfstring{\Cref{th:retour}}{Theorem \ref{th:retour}}}
\label{sec:app_retour}
In this section, for the sake of completeness we prove the global approximate controllability result for the Navier-Stokes equations posed on $\T^d$, $d=2,3$, as is stated in \Cref{th:retour}. We start by recalling the following results of \cite{fursikov1999exact}, written in our framework.
\begin{theorem}[{\cite[Theorem 1.2]{fursikov1999exact}}]
\label{th:A_1}
Let $d=2,3$, $\omega\subset\T^d$ a nonempty open set and $T>0$. For all $u_0 \in V_1$ there exists a control $f\in L^2(0,T;L^2(\T^d)^d)$ with $\supp (f)\subset [0,T]\times\omega$ such that \eqref{eq:NS} has a unique strong solution satisfying $u(T)=0$.
\end{theorem}
The previous theorem is a direct consequence of \cite[Theorem 1.2]{fursikov1999exact} by taking zero source term and zero trajectory. The next result states approximate controllability in a non explicit small-time starting from smooth data.

\begin{theorem}[{\cite[Theorem 1.6]{fursikov1999exact}}]
\label{th:A_2}
Let $d=2,3$, $\omega\subset\T^d$ a nonempty open set and $K>0$. For all $\eps>0$ and $u_0,u_1\in H\cap C^{2,\alpha}(\T^d)^d$ with $\|u_0\|^2_{C^{2,\alpha}} + \|u_1\|^2_{C^{2,\alpha}}\leq K$, there exist a time $T_{\eps,K}>0$ and a control $f\in L^2(0,T_{\eps,K};L^2(\T^d)^d)$ with $\supp (f)\subset [0,T_{\eps,K}]\times\omega$ such that \eqref{eq:NS} posed in $(0,T_{\eps,K})$ has a unique strong solution $u$ satisfying
\[\|u(T_{\eps,K})-u_1\|_{V_1}\leq \eps,\]
moreover for $K$ fixed $T_{\eps,K}\rightarrow 0$ as $\eps\to0$.
\end{theorem}
The previous theorem follows from \cite[Theorem 1.6]{fursikov1999exact}, stated for the Boussinesq equations, by taking temperature $\theta=0$ (see \cite[Theorem 1.6, Section 5]{fursikov1999exact}).

\begin{proof}[Proof of \cref{th:retour}]
Let $d=2,3$, $\omega\subset\T^d$ a nonempty open set, $T>0$, $u_0, u_T \in V_1$ and $\eps>0$. By \Cref{th:A_1}, we can find a control $f_1\in L^2(0,T/2;L^2(\T^d)^d)$ with $\supp (f_1)\subset [0,T/2]\times\omega$ such that \eqref{eq:NS} has a unique strong solution on $[0,T/2]$ satisfying $u(T/2)=0$. Now for $u_T \in V_1$, there exists $\widetilde{u_T}\in V_1\cap C^{\infty}(\T^d)^d$, such that $\|\widetilde{u_T}-u_T\|_{V_1}\leq \eps/2$. The next step is to use \Cref{th:A_2}, with initial datum $0$ and final datum $\widetilde{u_T}$. Take $K>0$ such that $\|\widetilde{u_T}\|^2_{C^{2,\alpha}}\leq K$. By \Cref{th:A_2}, for all $\eps'>0$, there exist a time $T_{\eps',K}>0$ and a control $f_2\in L^2(0,T_{\eps',K};L^2(\T^d)^d)$ with $\supp (f_2)\subset [0,T_{\eps',K}]\times\omega$ such that \eqref{eq:NS} posed in $(0,T_{\eps',K})$ has a unique strong solution $v$ with $v(0)=0$ satisfying
\[\|v(T_{\eps',K})-\widetilde{u_T}\|_{V_1}\leq \eps',\]
moreover, for $K$ fixed $T_{\eps',K}\rightarrow 0$ as $\eps'\to0$. Since $K$ only depends on $\widetilde{u_T}$, we can choose $\eps'\leq \eps/2$ such that $T_{\eps',K}\leq T/2$. Finally, we define $f\in L^2(0,T;L^2(\T^d)^d)$ with $\supp (f)\subset [0,T]\times\omega$ by 
\[f(t)=\begin{cases}
f_1(t), & t \in [0,T/2] \\
0, & t \in (T/2,T-T_{\eps',K}] \\
f_2(t-T+T_{\eps',K}), & t\in (T-T_{\eps',K},T].
\end{cases}\]
The solution $u$ obtained by concatenation on each interval belongs to $X_T$, by uniqueness it is the unique strong solution on $[0,T]$ and 
\[\|u(T)-u_T\|_{V_1}\leq \|v(T_{\eps',K})-\widetilde{u_T}\|_{V_1}+\|u_T-\widetilde{u_T}\|_{V_1}\leq \eps.\]
\end{proof}

\section{Proof of \texorpdfstring{\Cref{th:continuity-3D}}{Theorem \ref{th:continuity-3D}}}
\label{sec:app_WP_3D}
Here we follow \cite[Sections 1.3 and 1.4]{Armen_3D}. We first state two lemmas. In this section, we set $\Lambda=\|\Hat{u}\|_{X_T}$ and $c$ denotes a positive constant depending only on $\T^3$.
\begin{lemma}
\label{lem:B1}
For all $a,b\in H^2(\T^3)^3$ and for all $a,b\in X_T$ respectively, we have
\[\|(a\cdot \nabla)b\|_{L^2}\leq c\|a\|_{H^1}\|b\|_{H^1}^{1/2}\|b\|_{H^2}^{1/2}, \qquad \qquad \|\P(a\cdot \nabla)b\|_{L^2}\leq C_1\|a\|_{X_T}\|b\|_{X_T},\]
where $C_1=cT^{1/4}$.
\end{lemma}
\begin{proof}
By Hölder inequality, the embedding $H^1 \subset L^6$ and $\|f\|_{L^3}\leq \|f\|_{L^2}^{1/2}\|f\|_{L^6}^{1/2}$, we deduce
\[\|(a\cdot \nabla)b\|_{L^2}\leq \|a\|_{L^6}\|\nabla b\|_{L^3} \leq c\|a\|_{H^1}\|\nabla b\|_{H^1}^{1/2}\|b\|_{H^2}^{1/2}.\]
The second inequality is obtained taking square, integrating on $(0,T)$ and Cauchy-Schwarz inequality. 
\end{proof}

\begin{lemma}
\label{lem:B2}
Let $g\in L^2(0,T;H)$ and $\Hat{u}\in X_T$. Then the problem
\begin{equation}
\label{eq:linearized}
\partial_t w-\Delta w+\mathsf B(\Hat{u},w)=g, \qquad w(0)=0,
\end{equation}
has a unique strong solution $w\in X_T$, $\partial_t w\in L^2(0,T;H)$ and $\|w\|_{X_T}\leq C_2 \|g\|_{L^2(0,T;L^2)}$, where $C_2$ depends only on $T$ and $\|\Hat{u}\|_{X_T}$. 
\end{lemma}
\begin{proof}
By classical Galerkin arguments using the projection onto Fourier modes, we find a solution $w\in L^2(0,T;V_2)$, $\partial_tw\in L^2(0,T;H)$. By \cite[Theorem II.5.13]{BoyerFabrie}, $w\in C([0,T];V_1)$, thus $w\in X_T$. By \cite[Theorem II.5.12]{BoyerFabrie} and taking the scalar product of \eqref{eq:linearized} with $(I-\Delta)w$, we get 
\[\dfrac{1}{2}\dfrac{d}{dt}\|w\|_{H^1}^2+\|w\|_{H^2}^2=\|w\|_{H^1}^2+\Big(g- B(\Hat{u},w),(I-\Delta)w\Big).\]
By \Cref{lem:B1} and the Young inequality
\[\dfrac{1}{2}\dfrac{d}{dt}\|w\|_{H^1}^2+\|w\|_{H^2}^2\leq \left(2+c(\|\Hat{u}\|_{H^1}^4+ \|\Hat{u}\|_{H^1} \|\Hat{u}\|_{H^2})\right)\|w\|_{H^1}^2+2\|g\|_{L^2}^2. \]
Since $\int_0^T \left(2+c(\|\Hat{u}\|_{H^1}^4+ \|\Hat{u}\|_{H^1} \|\Hat{u}\|_{H^2})\right) \leq 2T+c(T\Lambda^4+T^{1/2}\Lambda^2)$, Gronwall's lemma with $w(0)=0$ gives  $\|w\|_{X_T}\leq C_2 \|g\|_{L^2(0,T;H)}$. This estimate applied to the differences of two solutions gives uniqueness.
\end{proof}

\begin{proof}[Proof of \cref{th:continuity-3D}]
Let $h=\eta-\Hat{\eta}$. Since $\mathsf Q(\Hat{u}+w)=\mathsf Q(\Hat{u})+ \mathsf B (\Hat{u},w)+ \mathsf Q(w)$, $u=\Hat{u}+w$ is a strong solution of \eqref{eq:projected-NS} with data $(u_0,\eta)$ if and only if $w\in X_T$, $\partial_t w \in L^2(0,T;H)$ and 
\[\partial_t w-\Delta w+\mathsf B(\Hat{u},w)=h-\mathsf Q(w), \qquad w(0)=0.\]
By \Cref{lem:B1} and $(w\cdot \nabla)w-(v\cdot \nabla)v=(w\cdot \nabla)(w-v)+((w-v)\cdot \nabla)v$ we get
\[\|\mathsf Q(w)\|_{L^2(0,T;H)}\leq C_1\|w\|^2_{X_T}, \qquad \|\mathsf Q(w)-\mathsf Q(v)\|_{L^2(0,T;H)}\leq C_1(\|w\|_{X_T}+\|v\|_{X_T})\|w-v\|_{X_T}.\]
By \Cref{lem:B2}, the map $\Pi:L^2(0,T;H) \mapsto X_T$ that associates to each $g$ the unique strong solution $w$ of \eqref{eq:linearized} is well-defined. Let $\rho=1/(4C_1C_2)$ and $\delta=\rho/(2C_2)$. If $\|h\|_{L^2(0,T;H)}\leq \delta$, the map $\Pi(h-\mathsf Q(w))$ sends the closed ball $\mathcal{B}_\rho$ of $X_T$ to itself and is contractive. Therefore, it has a fixed point $w\in \mathcal{B}_\rho$. Moreover
\[\|w\|_{X_T}\leq C_2\|h\|_{L^2(0,T;H)}+C_2\|\mathsf Q(w)\|_{L^2(0,T;H)}\leq C_2\|h\|_{L^2(0,T;H)}+\dfrac{1}{4}\|w\|_{X_T}.\]
From this, we conclude $\|u-\Hat{u}\|_{X_T}\leq \tfrac{4}{3}C_2 \|\eta-\Hat{\eta}\|_{L^2(0,T;H)}$. Finally, uniqueness is ensured by \cite[Chapter II, Theorem 7.2]{FMRT01}.
\end{proof}
\bibliographystyle{siam}
\bibliography{biblio}

@article{AS05,
  author  = {Agrachev, Andrey A. and Sarychev, Andrey V.},
  title   = {Navier--{S}tokes equations: controllability by means of low modes forcing},
  journal = {Journal of Mathematical Fluid Mechanics},
  volume  = {7},
  number  = {1},
  pages   = {108--152},
  year    = {2005},
  doi     = {10.1007/s00021-004-0110-1}
}

@article{AS06,
  author  = {Agrachev, Andrey A. and Sarychev, Andrey V.},
  title   = {Controllability of 2{D} {E}uler and {N}avier--{S}tokes equations by degenerate forcing},
  journal = {Communications in Mathematical Physics},
  volume  = {265},
  number  = {3},
  pages   = {673--697},
  year    = {2006},
  doi     = {10.1007/s00220-006-0002-8}
}

@article{Shi18,
  author  = {Shirikyan, Armen},
  title   = {Control theory for the {B}urgers equation: Agrachev--{S}arychev approach},
  journal = {Pure and Applied Functional Analysis},
  volume  = {3},
  number  = {1},
  pages   = {219--240},
  year    = {2018}
}

@article{nersesyan2021proof,
  title={A proof of approximate controllability of the 3{D} {N}avier--{S}tokes system via a linear test},
  author={Nersesyan, Vahagn},
  journal={SIAM Journal on Control and Optimization},
  volume={59},
  number={4},
  pages={2411--2427},
  year={2021},
  publisher={SIAM}
}

@article{Coron96,
 author = {Coron, J.-M.},
 title = {On the controllability of 2-{D} incompressible perfect fluids},
 fjournal = {Journal de Math{\'e}matiques Pures et Appliqu{\'e}es. Neuvi{\`e}me S{\'e}rie},
 journal = {J. Math. Pures Appl. (9)},
 issn = {0021-7824},
 volume = {75},
 number = {2},
 pages = {155--188},
 year = {1996},
 language = {English},
 zbMATH = {891059},
 Zbl = {0848.76013}
}

@article{Rodrigues2006,
  author  = {Rodrigues, S{\'e}rgio S.},
  title   = {Navier--{S}tokes equation on the rectangle: Controllability by means of low mode forcing},
  journal = {Journal of Dynamical and Control Systems},
  volume  = {12},
  number  = {4},
  pages   = {517--562},
  year    = {2006},
  doi     = {10.1007/s10883-006-0004-z}
}

@article{PhanRodrigues2019,
  author  = {Phan, Duy and Rodrigues, S{\'e}rgio S.},
  title   = {Approximate controllability for {Navier--Stokes} equations in {3D} rectangles under {Lions} boundary conditions},
  journal = {Journal of Dynamical and Control Systems},
  volume  = {25},
  number  = {3},
  pages   = {351--376},
  year    = {2019},
  doi     = {10.1007/s10883-018-9412-0}
}

@article{Phan2021,
  author  = {Phan, Duy},
  title   = {Approximate controllability for {Navier--Stokes} equations in {3D} cylinders under {Lions} boundary conditions by an explicit saturating set},
  journal = {Evolution Equations and Control Theory},
  volume  = {10},
  number  = {1},
  pages   = {199--227},
  year    = {2021},
  doi     = {10.3934/eect.2020062}
}

@inproceedings{Rodrigues2007,
  author    = {Rodrigues, S{\'e}rgio S.},
  title     = {Controllability of nonlinear {PDEs} on compact {Riemannian} manifolds},
  booktitle = {Proceedings of the Workshop on Mathematical Control Theory and Finance},
  address   = {Lisbon, Portugal},
  pages     = {462--493},
  year      = {2007}
}

@book{Temam,
  title={Navier--Stokes equations and nonlinear functional analysis},
  author={Temam, Roger},
  year={1995},
  publisher={SIAM}
}

@book{BoyerFabrie,
 author = {Boyer, Franck and Fabrie, Pierre},
 title = {Mathematical tools for the study of the incompressible {Navier}-{Stokes} equations and related models},
 fseries = {Applied Mathematical Sciences},
 series = {Appl. Math. Sci.},
 issn = {0066-5452},
 volume = {183},
 isbn = {978-1-4614-5974-3; 978-1-4614-5975-0},
 year = {2013},
 publisher = {New York, NY: Springer},
 language = {English},
 doi = {10.1007/978-1-4614-5975-0},
}

@unpublished{BDP26,
  author = {Buffe, R{\'e}mi and Duca, Alessandro and Parada, Hugo},
  title  = {A nonlinear {S}tone-{W}eierstrass problem on compact manifolds, with applications to control and randomly forced {PDE}s},
  note   = {\url{https://hal.science/hal-05800260v1}},
  year   = {2026}
}

@article{BDP26_nash,
  title={Saturating spaces for the squared-gradient nonlinearity on compact {R}iemannian manifolds via {N}ash embeddings},
  author={Buffe, R{\'e}mi and Duca, Alessandro and Parada, Hugo},
  journal={arXiv preprint arXiv:2610.29952},
  year={2026}
}

@article {Armen_3D,
    AUTHOR = {Shirikyan, Armen},
     TITLE = {Approximate controllability of three-dimensional
              {N}avier-{S}tokes equations},
   JOURNAL = {Comm. Math. Phys.},
  FJOURNAL = {Communications in Mathematical Physics},
    VOLUME = {266},
      YEAR = {2006},
    NUMBER = {1},
     PAGES = {123--151},
      ISSN = {0010-3616,1432-0916},
   MRCLASS = {93B05 (35Q30 76D05 76D55 93C20)},
  MRNUMBER = {2231968},
MRREVIEWER = {Emmanuel\ Creus\'e},
       DOI = {10.1007/s00220-006-0007-3},
       URL = {https://doi.org/10.1007/s00220-006-0007-3},
}

@article {Coron_Fursk_2D,
    AUTHOR = {Coron, Jean-Michel and Fursikov, Andrei V.},
     TITLE = {Global exact controllability of the {$2$}{D} {N}avier-{S}tokes
              equations on a manifold without boundary},
   JOURNAL = {Russian J. Math. Phys.},
  FJOURNAL = {Russian Journal of Mathematical Physics},
    VOLUME = {4},
      YEAR = {1996},
    NUMBER = {4},
     PAGES = {429--448},
      ISSN = {1061-9208},
   MRCLASS = {93C20 (35Q30 76D05 93B05)},
  MRNUMBER = {1470445},
MRREVIEWER = {Sergei\ A.\ Avdonin},
}

@article {Glass_3D,
    AUTHOR = {Glass, Olivier},
     TITLE = {Contr\^olabilit\'e{} exacte fronti\`ere de l'\'equation
              d'{E}uler des fluides parfaits incompressibles en dimension 3},
   JOURNAL = {C. R. Acad. Sci. Paris S\'er. I Math.},
  FJOURNAL = {Comptes Rendus de l'Acad\'emie des Sciences. S\'erie I.
              Math\'ematique},
    VOLUME = {325},
      YEAR = {1997},
    NUMBER = {9},
     PAGES = {987--992},
      ISSN = {0764-4442},
   MRCLASS = {35Q30 (76C99 93B05 93C20)},
  MRNUMBER = {1485616},
MRREVIEWER = {Rodolfo\ Salvi},
       DOI = {10.1016/S0764-4442(97)89091-X},
       URL = {https://doi.org/10.1016/S0764-4442(97)89091-X},
}

@article{fursikov1999exact,
  title={Exact controllability of the {N}avier-{S}tokes and {B}oussinesq equations},
  author={Fursikov, Andrei V and Imanuvilov, O Yu},
  journal={Russian Mathematical Surveys},
  volume={54},
  number={3},
  pages={565--618},
  year={1999}
}

@incollection{Lions91,
    author={Lions, Jacques-Louis}, title={Exact controllability for distributed systems. {S}ome trends and some problems}, 
    booktitle={Applied and Industrial Mathematics (Venice, 1989)}, series={Math. Appl.}, 
    volume={56}, 
    pages={59--84}, 
    publisher={Kluwer Acad. Publ.}, address={Dordrecht}, 
    year={1991}
}

@article{Ima01, 
    author={Imanuvilov, Oleg Yu.}, title={Remarks on exact controllability for the {N}avier--{S}tokes equations}, 
    journal={ESAIM Control Optim. Calc. Var.}, 
    volume={6}, 
    pages={39--72}, 
    year={2001}
}

@article{FGIP04, 
    author={Fern\'andez-Cara, Enrique and Guerrero, Sergio and Imanuvilov, Oleg Yu. and Puel, Jean-Pierre}, title={Local exact controllability of the {N}avier--{S}tokes system}, journal={J. Math. Pures Appl. (9)}, volume={83}, 
    number={12}, 
    pages={1501--1542}, 
    year={2004}
}

@article{FGIP06, 
    author={Fern\'andez-Cara, Enrique and Guerrero, Sergio and Imanuvilov, Oleg Yu. and Puel, Jean-Pierre}, title={Some controllability results for the {$N$}-dimensional {N}avier--{S}tokes and {B}oussinesq systems with {$N-1$} scalar controls}, journal={SIAM J. Control Optim.}, volume={45}, 
    number={1}, pages={146--173}, year={2006}, 
    doi={10.1137/04061965X}
}

@article{CG09, 
    author={Coron, Jean-Michel and Guerrero, Sergio}, 
    title={Local null controllability of the two-dimensional {N}avier--{S}tokes system in the torus with a control force having a vanishing component}, 
    journal={J. Math. Pures Appl. (9)}, volume={92}, 
    number={5}, 
    pages={528--545}, 
    year={2009}, 
    doi={10.1016/j.matpur.2009.05.015}
}

@article{CL14, 
    author={Coron, Jean-Michel and Lissy, Pierre}, 
    title={Local null controllability of the three-dimensional {N}avier--{S}tokes system with a distributed control having two vanishing components}, 
    journal={Invent. Math.}, volume={198}, 
    number={3}, 
    pages={833--880}, 
    year={2014}, 
    doi={10.1007/s00222-014-0512-5}
}

@article{Coron93, 
    author={Coron, Jean-Michel}, title={Contr\^olabilit\'e exacte fronti\`ere de l'\'equation d'{E}uler des fluides parfaits incompressibles bidimensionnels}, journal={C. R. Acad. Sci. Paris S\'er. I Math.}, 
    volume={317}, 
    pages={271--276}, year={1993}
}

@article{Coron96NS, 
    author={Coron, Jean-Michel}, title={On the controllability of the 2-{D} incompressible {N}avier--{S}tokes equations with the {N}avier slip boundary conditions}, journal={ESAIM Control Optim. Calc. Var.}, 
    volume={1}, 
    pages={35--75}, year={1996}
}

@book{Coron07, 
    author={Coron, Jean-Michel}, title={Control and Nonlinearity}, series={Mathematical Surveys and Monographs}, 
    volume={136}, 
    publisher={American Mathematical Society}, 
    address={Providence, RI}, year={2007}
}

@article{CMS20, 
    author={Coron, Jean-Michel and Marbach, Fr\'ed\'eric and Sueur, Franck}, 
    title={Small-time global exact controllability of the {N}avier--{S}tokes equation with {N}avier slip-with-friction boundary conditions}, journal={J. Eur. Math. Soc. (JEMS)}, 
    volume={22}, 
    number={5}, 
    pages={1625--1673}, 
    year={2020}, doi={10.4171/jems/952}
}

@article{CMSZ19, 
    author={Coron, Jean-Michel and Marbach, Fr\'ed\'eric and Sueur, Franck and Zhang, Ping}, 
    title={Controllability of the {N}avier--{S}tokes equation in a rectangle with a little help of a distributed phantom force}, journal={Ann. PDE}, 
    volume={5}, 
    number={2}, 
    pages={Paper No. 17}, 
    year={2019}, 
    doi={10.1007/s40818-019-0073-4}
}

@article{NR25b, 
    author={Nersesyan, Vahagn and Rissel, Manuel}, 
    title={Global controllability of {B}oussinesq flows by using only a temperature control}, journal={Arch. Ration. Mech. Anal.}, 
    volume={249}, 
    pages={Paper No. 58}, 
    year={2025}, 
    doi={10.1007/s00205-025-02128-6}
}

@article{Ris26, 
    author={Rissel, Manuel}, title={Approximate controllability of {B}oussinesq channel flows only through the temperature}, journal={SIAM J. Control Optim.}, volume={64}, 
    number={1}, 
    pages={59--75}, 
    year={2026}, doi={10.1137/25M1746276}
}

@article{HM06, 
    author={Hairer, Martin and Mattingly, Jonathan C.}, title={Ergodicity of the 2{D} {N}avier--{S}tokes equations with degenerate stochastic forcing}, journal={Ann. of Math. (2)}, volume={164}, 
    number={3}, 
    pages={993--1032}, 
    year={2006}, doi={10.4007/annals.2006.164.993}
}

@article{Shi07, 
    author={Shirikyan, Armen}, title={Exact controllability in projections for three-dimensional {N}avier--{S}tokes equations}, journal={Ann. Inst. H. Poincar\'e Anal. Non Lin\'eaire}, 
    volume={24}, 
    number={4}, 
    pages={521--537}, 
    year={2007}, 
    doi={10.1016/j.anihpc.2006.04.002}
}

@article{Ners10, 
    author={Nersisyan, Hayk}, title={Controllability of 3{D} incompressible {E}uler equations by a finite-dimensional external force}, 
    journal={ESAIM Control Optim. Calc. Var.}, 
    volume={16}, 
    number={3}, 
    pages={677--694}, 
    year={2010}, 
    doi={10.1051/cocv/2009017}
}

@article{Ners11, 
    author={Nersisyan, Hayk}, title={Controllability of the 3{D} compressible {E}uler system}, journal={Comm. Partial Differential Equations}, 
    volume={36}, 
    number={9}, 
    pages={1544--1564}, 
    year={2011}, doi={10.1080/03605302.2011.596605}
}

@incollection{Agr14, 
    author={Agrachev, Andrei A.}, title={Some open problems}, booktitle={Geometric Control Theory and Sub-{R}iemannian Geometry}, series={Springer INdAM Ser.}, volume={5}, 
    pages={1--13}, publisher={Springer}, address={Cham}, 
    year={2014}
}

@article{NR25, 
    author={Nersesyan, Vahagn and Rissel, Manuel}, 
    title={Localized and degenerate controls for the incompressible {N}avier--{S}tokes system}, journal={Comm. Pure Appl. Math.}, volume={78}, 
    number={7}, 
    pages={1285--1319}, 
    year={2025}, doi={10.1002/cpa.22246}
}

@misc{Ris25, 
    author={Rissel, Manuel}, title={Controllability of {B}oussinesq flows driven by finite-dimensional and physically localized forces}, note={arXiv:2506.19764}, 
    year={2025}
}

@article{Ner24, 
    author={Nersesyan, Vahagn}, title={The complex {G}inzburg--{L}andau equation perturbed by a force localised both in physical and {F}ourier spaces}, 
    journal={Ann. Sc. Norm. Super. Pisa Cl. Sci. (5)}, 
    volume={25}, 
    number={2}, 
    pages={1203--1223}, 
    year={2024}, doi={10.2422/2036-2145.202105_084}
}

@inproceedings{PR15, 
    author={Phan, Duy and Rodrigues, S\'ergio S.}, 
    title={Approximate controllability for equations of fluid mechanics with a few body controls}, booktitle={Proceedings of the 2015 European Control Conference (ECC), Linz}, 
    pages={2682--2687}, 
    year={2015}, 
    doi={10.1109/ECC.2015.7330943}
}

@incollection{Diaz96, 
    author={D{\'\i}az, Jes{\'u}s Ildefonso}, 
    title={Obstruction and some approximate controllability results for the {B}urgers equation and related problems}, booktitle={Control of Partial Differential Equations and Applications (Laredo, 1994)}, series={Lecture Notes in Pure and Appl. Math.}, 
    volume={174}, 
    pages={63--76}, 
    publisher={Dekker}, 
    address={New York}, 
    year={1996}
}

@incollection{FI95, 
    author={Fursikov, Andrei V. and Imanuvilov, Oleg Yu.}, 
    title={On controllability of certain systems simulating a fluid flow}, 
    booktitle={Flow Control (Minneapolis, MN, 1992)}, series={IMA Vol. Math. Appl.}, volume={68}, 
    pages={149--184}, publisher={Springer}, 
    address={New York}, 
    year={1995}
}

@phdthesis{Henry78,
  author = {Henry, J.},
  title  = {Contr\^ole d'un r\'eacteur enzymatique \`a l'aide de mod\`eles \`a param\`etres distribu\'es : quelques probl\`emes de contr\^olabilit\'e de syst\`emes paraboliques},
  school = {Universit\'e Paris VI},
  year   = {1978}
}

@article{FPZ95,
  author  = {Fabre, C. and Puel, J.-P. and Zuazua, E.},
  title   = {Approximate controllability of the semilinear heat equation},
  journal = {Proc. Roy. Soc. Edinburgh Sect. A},
  volume  = {125},
  year    = {1995},
  pages   = {31--61}
}

@article{FCZ00,
  author  = {Fern\'andez-Cara, E. and Zuazua, E.},
  title   = {Null and approximate controllability for weakly blowing up semilinear heat equations},
  journal = {Ann. Inst. H. Poincar\'e Anal. Non Lin\'eaire},
  volume  = {17},
  number  = {5},
  year    = {2000},
  pages   = {583--616}
}

@inproceedings{shirikyan2016global,
  title={Global controllability and mixing for the {B}urgers equation with localised finite-dimensional external force},
  author={Shirikyan, Armen},
  booktitle={New trends in Differential Equations, Control Theory and Optimization: Proceedings of the 8th Congress of Romanian Mathematicians},
  pages={293--300},
  year={2016},
  organization={World Scientific}
}

@article{chapouly2009global,
  title={On the global null controllability of a {N}avier--{S}tokes system with {N}avier slip boundary conditions},
  author={Chapouly, Marianne},
  journal={Journal of Differential Equations},
  volume={247},
  number={7},
  pages={2094--2123},
  year={2009},
  publisher={Elsevier}
}

@book{FMRT01,
  author    = {Foias, C. and Manley, O. and Rosa, R. and Temam, R.},
  title     = {Navier--Stokes Equations and Turbulence},
  series    = {Encyclopedia of Mathematics and its Applications},
  volume    = {83},
  publisher = {Cambridge University Press},
  address   = {Cambridge},
  year      = {2001}
}

\end{document}